\documentclass[11pt,a4paper]{article}
\usepackage[T1]{fontenc}
\usepackage[utf8]{inputenc}
\usepackage{lmodern}
\usepackage{amsmath,amssymb,amsthm,mathtools}
\usepackage{microtype}
\usepackage{tikz}
\usepackage[font=small,labelfont=bf,labelsep=period]{caption}
\usepackage{booktabs,enumitem,needspace}
\usepackage[width=153mm,height=242mm,headheight=15pt,headsep=6mm,footskip=10mm]{geometry}
\usepackage{fancyhdr,xcolor}
\usepackage[unicode,hypertexnames=false,bookmarksnumbered,bookmarksopen,bookmarksopenlevel=1]{hyperref}
\definecolor{accent}{RGB}{173,65,22}
\definecolor{ink}{RGB}{29,65,87}
\hypersetup{pdfauthor={Zhou Longfei},pdftitle={Minimum-Volume Projections of a Regular Simplex and Sharp Stability},colorlinks=true,allcolors=ink}
\setlist[enumerate]{label=\textup{(\roman*)},leftmargin=2.2em,topsep=4pt,itemsep=3.5pt,parsep=0pt}
\newcommand{\arxiv}[1]{\href{https://arxiv.org/abs/#1}{arXiv:#1}}
\newcommand{\doi}[1]{\href{https://doi.org/#1}{doi:\nolinkurl{#1}}}
\newtheoremstyle{result}{10pt plus 2pt minus 2pt}{6pt plus 1pt minus 1pt}%
  {\itshape}{}{\bfseries}{.}{.55em}{}
\theoremstyle{result}
\newtheorem{thm}{Theorem}[section]
\newtheorem{lem}[thm]{Lemma}
\newtheorem{cor}[thm]{Corollary}
\newtheorem{prop}[thm]{Proposition}
\theoremstyle{definition}
\newtheorem{exmp}[thm]{Example}
\newcommand{\stage}[1]{\par\addvspace{.6\baselineskip}\Needspace{4\baselineskip}\noindent\emph{#1.}\enspace\ignorespaces}
\newcommand{\R}{\mathbb R}
\newcommand{\tr}{\operatorname{tr}}
\newcommand{\diag}{\operatorname{diag}}
\newcommand{\conv}{\operatorname{conv}}

\newcommand{\rank}{\operatorname{rank}}
\newcommand{\Id}{\mathbf{1}}
\newcommand{\byline}{Zhou Longfei}
\newcommand{\E}{\mathbb E}
\newcommand{\cD}{\mathcal D}
\newcommand{\cH}{\mathcal H}
\newcommand{\cA}{\mathcal A}
\newcommand{\cM}{\mathcal M}
\newcommand{\cR}{\mathcal R}
\newcommand{\cT}{\mathcal T}
\newcommand{\dist}{\operatorname{dist}}
\newcommand{\row}{\operatorname{row}}
\begin{document}
\thispagestyle{plain}
\begin{center}
{\LARGE\bfseries Minimum-Volume Projections of a Regular Simplex\\ and Sharp Stability\par}
\medskip
\renewcommand{\thefootnote}{\fnsymbol{footnote}}
{\large\byline\footnote{\href{mailto:longfei.gabriel.zhou@gmail.com}{\texttt{longfei.gabriel.zhou@gmail.com}}}\par}
\end{center}
\begin{abstract}
Let $N$ be the number of vertices of a regular simplex of edge length $\sqrt2$.
For $1\le k\le N-1$ write $d=k+1$ and $N=qd+r$, where $0\le r<d$.
The least $k$-volume of an orthogonal projection in the affine span is
\[
 V_*=\frac{1}{k!}\sqrt{\frac{N}{q^{d-r}(q+1)^r}}.
\]
The minimizers are precisely the subspaces associated with partitions of the
vertices into $d$ blocks of sizes $q$ and $q+1$. For $d<N$, let $D$ be the Frobenius
distance to the nearest minimizing projector and let $V$ be the projected volume.
When $\log(V/V_*)\le 1/(15000N^2)$, the nearest minimizer is unique
and we recover its partition from the projected vertices. Moreover,
\[
 \limsup_{V\downarrow V_*,\,V>V_*}\frac{D}{\log(V/V_*)}
 =\begin{cases}
     2\sqrt{q-1},&r=0,\\
     \sqrt{4q+2},&r>0 .
   \end{cases}
\]
Every block subspace is a strict local minimum. At unit first-order
growth of the logarithmic volume, we characterize all directions
of maximal projector speed. In tangent dimension at least two, the
sharp distance bound to this finite set is asymptotically linear in
the squared speed deficit. We determine the exact bound for small
deficits in the weighted and ordinary Frobenius norms, with closed
formulas for balanced partitions.
\end{abstract}
\begingroup\small
\par
\endgroup

\section{Introduction and main results}

Project a regular simplex orthogonally onto a $k$-dimensional plane
in its affine span. If the projected vertices take exactly $k+1$
distinct values, these values are affinely independent.
Among such projections, the volume is least
precisely when the multiplicities differ by at most one. Can more
distinct images give a smaller volume? How close to a minimizing
subspace must a projection of nearly minimal volume be? If its distance
is nearly as large as possible, in which directions can it move?

We work with the simplex and its space of directions
\[
 \Delta_{N-1}=\conv\{e_1,\ldots,e_N\},\qquad
 U=\Id^\perp\subset\R^N .
\]
Translation by $-\Id/N$ puts the simplex in $U$ and leaves its orthogonal
projections onto subspaces of $U$ unchanged. For $1\le k\le N-1$, set
\[
 d=k+1,\qquad N=qd+r,\qquad 0\le r<d,\qquad M=q^{d-r}(q+1)^r .
\]
For an unordered partition $\cA$ into $d$ nonempty blocks put
\[
 H_{\cA}=\{x\in U:x_i=x_j\ \text{whenever }i,j\in a
                     \text{ for some }a\in\cA\}.
\]
The partition is \emph{balanced} if every block has size $q$ or $q+1$.

\Needspace{9\baselineskip}
\begin{thm}[Minimum and equality cases]\label{minimum}
For every $k$-dimensional subspace $H\subset U$ with orthogonal
projector $P_H$,
\begin{equation}\label{eq:minimum}
V(H):=|P_H\Delta_{N-1}|_k\ \ge\ V_*:=\frac1{k!}\sqrt{\frac{N}{M}}.
\end{equation}
Equality holds exactly for $H=H_{\cA}$ with $\cA$ balanced.
\end{thm}

For $H_{\cA}$ two projected vertices coincide exactly when their indices
are in the same block. Distinct partitions therefore give distinct
subspaces. The number of minimizers of a labeled simplex is
\[
 \#\cM=\frac{N!}{(q!)^{d-r}((q+1)!)^r(d-r)!\,r!}.
\]
Here $\cM$ denotes the family of minimizing subspaces. For $d=N$ it
consists of $U$ alone. For edge length $s$, multiply \eqref{eq:minimum} by
$(s/\sqrt2)^k$.

\stage{The discrete factor}
The minimum in \eqref{eq:minimum} is the value attributed to Filliman
\cite{filliman} in \cite[Conjecture 7]{survey} and
\cite[Conjecture 1.1]{pandis}, with $n=N-1$. The cases recorded there
include $k=1,2,N-2$ and $N\le7$. Theorem~\ref{minimum} also identifies
every minimizer.

Alonso-Gutiérrez and Brazitikos \cite[Theorem 1.2 and Section 5]{alonso}
give, in our normalization,
\begin{equation}\label{eq:continuous-bound}
k!V(H)\ge\sqrt N\,(d/N)^{d/2}.
\end{equation}
Indeed the original circumradius is $\sqrt{(N-1)/N}$. Scaling the
unit-circumradius formula gives
\[
 \sqrt d\left(\frac{d}{k}\right)^{k/2}
 \left(\frac{k}{N-1}\right)^{k/2}
 \left(\frac{N-1}{N}\right)^{k/2}
 =\sqrt N\,(d/N)^{d/2}.
\]
The ratio between the sharp and continuous bounds is
\[
 \frac{k! V_*}{\sqrt N\,(d/N)^{d/2}}
 =\sqrt{\frac{(N/d)^d}{M}},\qquad
 M=\max_{\substack{m_a\in\mathbb Z_{>0}\\\sum_{a=1}^d m_a=N}}
       \prod_{a=1}^d m_a .
\]
The ratio equals one for $r=0$ and exceeds one for $r>0$.
For example, $N=9$ and $k=3$ give
\[
 \begin{array}{@{}lcc@{}}
 \toprule
   &\text{Multiplicities}&\text{Volume}\\
 \midrule
 \text{Bound in \eqref{eq:continuous-bound}}&\text{continuous}&8/81\\
 \text{Global minimum}&(3,2,2,2)&\sqrt6/24\\
 \text{Strict local minimum}&(3,3,2,1)&\sqrt2/12\\
 \bottomrule
 \end{array}
\]

\subsection{Stability of subspaces and directions}

There are two distance questions. The first concerns the minimizing
subspace. Write
\[
 \eta(H)=\log\frac{V(H)}{V_*},\qquad
 D(H)=\min_{L\in\cM}\|P_H-P_L\|_F .
\]
For $\eta(H)\le 1/(15000N^2)$, Theorem~\ref{recover} identifies the
unique nearest minimizer and recovers its partition. For $2\le d<N$,
Theorem~\ref{sharp} gives
\[
 \limsup_{\eta(H)\downarrow0,\ \eta(H)>0}\frac{D(H)}{\eta(H)}
 =\begin{cases}2\sqrt{q-1},&r=0,\\ \sqrt{4q+2},&r>0.\end{cases}
\]
For planar projections this constant changes from $2$ at $N=6$ to
$\sqrt{10}$ at $N=7$. In a sharp direction one vertex moves toward
another block and the remaining vertices of its block move equally
in the opposite direction. For $r>0$ the source has size $q+1$ and the
destination size $q$ (Figure~\ref{fig:ray}).

The second question concerns the direction of motion. Continue to
assume $2\le d<N$. At a block space $H_{\cA}$, possibly unbalanced,
consider a right-differentiable path in the barycentric coordinates
of Section~\ref{sec:chart}, with $Z(0)=0$ and $Z(t)=tX+o(t)$ as
$t\downarrow0$. Normalize the velocity by $G(X)=1$, where $G$ is
the first variation of the logarithmic volume. Thus the logarithmic
volume has right derivative one. Write $\dot P$ for the right derivative
of the projector. If $m$ and $s$ are the largest and smallest block
sizes, Theorem~\ref{rays} gives
\[
 C_{\cA}=(m-1)(1+m/s),\qquad
 \Delta(X):=C_{\cA}-\tfrac12\|\dot P\|_F^2\ge0 .
\]
The zero set $\cR_*$ of this loss is finite. How far can a direction
of loss at most $\varepsilon$ lie from $\cR_*$?

Let $\omega_\nu(\varepsilon)$ be the largest such distance in the
weighted norm $\|X\|_m=\|\dot P\|_F/\sqrt2$ or the usual Frobenius
norm $\|X\|_F$. For every balanced partition except $(2,1)$ and all
sufficiently small $\varepsilon\ge0$,
\[
 \omega_\nu(\varepsilon)=
 \frac{2\kappa_\nu\varepsilon}
      {1+\sqrt{1-4\kappa_m^2\varepsilon}},
 \qquad \nu\in\{m,F\}.
\]
Table~\ref{tab:balanced} distinguishes configurations
with the same sharp projector ratio. For example,
\[
 \begin{array}{@{}c c c c@{}}
 \toprule
 \text{Block sizes}&\sqrt{2C_{\cA}}&\kappa_m&\kappa_F\\
 \midrule
 (3,2,2)&\sqrt{10}&1/\sqrt6&1/\sqrt3\\
 (3,3,2)&\sqrt{10}&\sqrt5/6&1/\sqrt3\\
 \bottomrule
 \end{array}
\]
For $(2,1)$ both moduli vanish. In tangent dimension at least two,
Theorem~\ref{modulus} gives both moduli as maxima over edges for
arbitrary partitions. Corollary~\ref{geometric} bounds the loss
directly in terms of $D(H)$ and $\eta(H)$.

\subsection{Two approaches to the minimum}

The direct proof begins with a lifted frame and a change of variables
(Sections~2 and~3). Both terms in the resulting identity admit bounds
in terms of the same defect $\cD$,
\[
 \eta=\underbrace{\log\E e^\Gamma}_{\displaystyle\ge B_0\cD}
   -\underbrace{\tfrac12(\cH-\log M)}_{\displaystyle\le(b_q/2)\cD},
 \qquad B_0>\frac{23}{100},\quad\frac{b_q}{2}<\frac{13}{60}.
\]
Sections~4--6 prove the two estimates, including a proof of the
determinant inequality of Ky \cite{ky} used here.
The strict separation of the constants yields the minimum and a
recovery procedure in Sections~7 and~8. Sections~\ref{sec:chart}--\ref{sec:constants}
derive local estimates for arbitrary partitions and specialize them
to projections of nearly minimal volume.

Section~\ref{sec:cube} gives a second deduction of the minimum and its equality
cases from Ky's cube-section theorem \cite{ky} and the Makai inequality
deduced by Lian and Xue \cite{lian} from the symmetric Mahler bound
\cite{mahler}. It also identifies which part of the stability estimate
transfers from the cube. The direct proof is independent of these two
extremal inequalities.

\section{From projections to isotropic frames}

Choose an orthonormal basis of $H$ as the rows of a $k\times N$ matrix.
Its columns $x_i$ are the projected vertices in these coordinates.
Conversely, a list arises this way exactly when
\begin{equation}\label{eq:frame}
\sum_i x_i=0,\qquad \sum_i x_ix_i^\top=I_k.
\end{equation}
Indeed the first equation puts the rows in $U$ and the second makes
them orthonormal. The original unit vertices satisfy the Löwner
contact identities
\[
 u_i=\sqrt{\frac{N}{N-1}}(e_i-\Id/N),\qquad
 \sum_i u_i=0,\qquad \frac{N-1}{N}\sum_i u_i u_i^\top=I_U .
\]
Projection and rescaling give \eqref{eq:frame}. The $x_i$ need not be unit
vectors or contacts of an ellipsoid of their hull.

\stage{An affine formulation}
For an affinely spanning list $p_i\in\R^k$, allowing repetitions, set
$X=[(p_i,1)]_{i=1}^N$ with the indicated columns and $Q=\conv\{p_i\}$.
The inequality in Theorem~\ref{minimum} is equivalent to
\begin{equation}\label{eq:affine-formulation}
\det(XX^\top)=\sum_{|I|=d}\det(X_I)^2
\ \le\ M(k!|Q|_k)^2.
\end{equation}
Both sides scale by $\det(A)^2$ under $p_i\mapsto Ap_i+b$. Subtracting
the mean and multiplying by the inverse square root of the centered
scatter matrix give \eqref{eq:frame} and $\det(XX^\top)=N$.

The first equality in \eqref{eq:affine-formulation} is Cauchy--Binet. When the list has
exactly $d$ distinct images, a nonzero minor selects one index from
each group. Hence
\[
 \frac{\det(XX^\top)}{(k!|Q|_k)^2}=\prod_a m_a,\qquad
 V(H_{\cA})=\frac{1}{k!}\sqrt{\frac{N}{\prod_a m_a}} .
\]

\stage{The lifted frame}
For a normalized list put $B=[b_1\ \cdots\ b_N]$ and define
\[
 \begin{aligned}
 b_i&=(x_i,1/\sqrt N), & c_i&=\|b_i\|^2, & v_i&=b_i/\sqrt{c_i},\\
 P&=B^\top B=P_H+\Id\Id^\top/N, & \rho_{ij}&=v_i^\top v_j,
 & t_{ij}&=\rho_{ij}^2.
 \end{aligned}
\]
The tight frame identity implies
\[
 BB^\top=\sum_i c_iv_iv_i^\top=I_d,\quad
 1/N\le c_i=P_{ii}\le1,\quad \sum_i c_i=d,\quad
 \sum_j c_jt_{ij}=1.
\]
We use the entropy and the sum over ordered pairs
\begin{equation}\label{eq:entropy-and-defect}
\mathcal H=\sum_i c_i\log(1/c_i),\qquad
\mathcal D=\sum_{i,j}c_i c_j t_{ij}(1-|\rho_{ij}|).
\end{equation}
In particular $\cD=0$ precisely when each pair of directions is
parallel or orthogonal.

\section{The exact transport identity}

Let $\varphi,\Phi$ denote the standard normal density and distribution
function. Set $S=1-\Phi$, $h=-\log S$, $G_i=v_i^\top g$ and
$C=\{\sum_i t_i b_i:t_i\ge0\}$. Consider
\[
 \begin{aligned}
 T(g)&=\sum_i c_i^{3/2}h(G_i)v_i,\\
 DT(g)&=\sum_i c_i a_i v_iv_i^\top,\qquad
 a_i=\sqrt{c_i}\,h'(G_i).
 \end{aligned}
\]
Since $h'=\varphi/S>0$ and the $v_i$ span, $DT(g)\succ0$.
Integration along segments proves injectivity. The coefficients in
$T(g)$ are positive, so $T(g)\in\operatorname{int} C$.

\stage{The image of the map}
For $y\in\operatorname{int}C$ define
\[
 J(s)=\int_0^s h(t)\,dt,\qquad
 F_y(g)=\sum_i c_i^{3/2}J(v_i^\top g)-y^\top g .
\]
The bound $h(t)\le2\Phi(t)$ for $t\le0$ gives $\inf J>-\infty$.
Also $J(s)/s\to\infty$ as $s\to+\infty$. Along a divergent sequence
pass to a subsequence with $g/\|g\|\to w$. There are two cases,
\[
 \begin{aligned}
 v_i^\top w>0\ \text{for some }i
   &\ \Longrightarrow\ J(v_i^\top g)/\|g\|\to\infty,\\
 v_i^\top w\le0\ \text{for all }i
   &\ \Longrightarrow\ y^\top w<0 .
 \end{aligned}
\]
The second implication uses a small ball about $y$ in $C$. Both cases
give coercivity, so $F_y$ has a minimizer satisfying $T(g)=y$.
The inverse function theorem now gives a smooth global inverse.

\stage{The change of variables}
At last coordinate $u>0$ the section of $C$ is
$\sqrt N\,u\,P_H\Delta_{N-1}$. Its boundary has zero ambient volume,
and integration in $u$ gives
\[
 L:=\int_C e^{-\sqrt N y_d}\,dy
 =V(H)\int_0^\infty e^{-\sqrt N u}(\sqrt N u)^k\,du
 =\frac{k!V(H)}{\sqrt N}.
\]
For $g\sim N(0,I_d)$ define
$\Gamma=\log\det DT(g)-\sum_i c_i\log a_i$.
Since $\sqrt N T_d=\sum_i c_i h(G_i)$ and $e^{-h}h'=\varphi$,
\[
 \begin{aligned}
 e^{-\sqrt N T_d}\det DT
 &= e^{\Gamma-\cH/2}\prod_i\varphi(G_i)^{c_i}\\
 &= e^{\Gamma-\cH/2}(2\pi)^{-d/2}e^{-\|g\|^2/2}.
 \end{aligned}
\]
The second equality uses $\sum_i c_iG_i^2=\|g\|^2$. We conclude that
\begin{equation}\label{eq:transport}
L=e^{-\mathcal H/2}\mathbb E e^\Gamma,\qquad
\eta=\log\mathbb E e^\Gamma-\tfrac12(\mathcal H-\log M).
\end{equation}
This is the exponential transport underlying reverse Brascamp--Lieb
estimates \cite{barthe,lyz}. The nonnegative integral gives
$\E e^\Gamma=e^{\cH/2}L<\infty$. Lemma~\ref{det} then gives
$0\le\Gamma\le e^\Gamma$, justifying Jensen's inequality.
Discarding $\Gamma$ recovers the entropy estimate in
\cite[Section 5]{alonso}.

\section{A pairwise determinant remainder}

\begin{lem}[Pairwise determinant bound]\label{det}
For any unit frame with $c_i>0$, $\sum_i c_iv_iv_i^\top=I_d$ and arbitrary $a_i>0$, set $R=\sum_i
c_i a_i v_iv_i^\top$. Then, for $f(s)=|s|-1+e^{-|s|}$,
\begin{equation}\label{eq:determinant-remainder}
\log\det R-\sum_i c_i\log a_i
\ \ge\ \frac12\sum_{i,j}c_i c_j t_{ij} f(\log a_i-\log a_j).
\end{equation}
\end{lem}

This is Ky's inequality \cite[Lemma 3.1]{ky} for the potentials $\log a_i$.
The factor $1/2$ accounts for ordered pairs. The proof below realizes
the scalar remainder as a squared distance, which we will use again
for Gaussian averaging.

\begin{proof}
For $t>0$ the difference
\[
 t-1-\log t-f(\log t)=
 \begin{cases}
  0,&0<t\le1,\\
  t-1/t-2\log t,&t\ge1
 \end{cases}
\]
is nonnegative, since the derivative in the second case is $(1-1/t)^2$.

\stage{A squared distance}
In $L^2(\R)$ define
\[
 k_s(z)=\sqrt2 e^{z-s}\Id_{\{z\le s\}},\qquad
 \Psi(x)=2^{-1/2}\int_0^x k_s\,ds .
\]
Integration to $\min(s,t)$ gives $\langle k_s,k_t\rangle=e^{-|s-t|}$.
In particular $s\mapsto k_s$ is norm-continuous and
\begin{equation}\label{eq:squared-distance}
\|\Psi(x)-\Psi(y)\|^2=\tfrac12\int_y^x\!\int_y^x e^{-|s-t|}\,ds\,dt=f(x-y).
\end{equation}

\stage{From eigenvalues to pairs}
For an orthonormal eigenbasis $w_\ell$ of $R$ with eigenvalues
$\sigma_\ell$, put $p_{\ell i}=c_i(w_\ell^\top v_i)^2$. Then
\[
 \sum_i p_{\ell i}=1,\qquad
 \sum_i p_{\ell i}a_i=\sigma_\ell,\qquad \sum_\ell p_{\ell i}=c_i.
\]
Write $U_i=\Psi(\log a_i)$. The scalar bound and \eqref{eq:squared-distance} yield
\[
 \begin{aligned}
 \log\det R-\sum_i c_i\log a_i
 &=\sum_{\ell,i}p_{\ell i}\left[\frac{a_i}{\sigma_\ell}-1
                      -\log\frac{a_i}{\sigma_\ell}\right]\\
 &\ge\sum_{\ell,i}p_{\ell i}\|U_i-\Psi(\log\sigma_\ell)\|^2\\
 &\ge\sum_i c_i\|U_i\|^2-\sum_\ell\left\|\sum_i p_{\ell i}U_i\right\|^2 .
 \end{aligned}
\]
The last step minimizes each sum of squares at its weighted mean.
Adding the off-diagonal terms to the subtracted sum gives the upper bound
\[
 \sum_{\ell,m}\left\|\sum_i c_i(w_\ell^\top v_i)(w_m^\top v_i)U_i\right\|^2
 =\sum_{i,j}c_ic_jt_{ij}\langle U_i,U_j\rangle .
\]
Indeed the two basis sums each give $v_i^\top v_j$. With
$\omega_{ij}=c_ic_jt_{ij}$, symmetry and $\sum_j\omega_{ij}=c_i$
give the lower bound
\[
 \sum_i c_i\|U_i\|^2-\sum_{i,j}\omega_{ij}\langle U_i,U_j\rangle
 =\tfrac12\sum_{i,j}\omega_{ij}\|U_i-U_j\|^2 .
\]
Now apply \eqref{eq:squared-distance}.
\end{proof}

\section{Gaussian averaging}

\begin{lem}[Gaussian remainder]\label{gaussian}
The remainder in \eqref{eq:transport} satisfies
\begin{equation}\label{eq:gaussian-bound}
\mathbb E\Gamma\ge B_0\mathcal D,\qquad
B_0=\int_{\mathbb R}\frac{\varphi(t)^3}{S(t)}\,dt>\frac{23}{100}.
\end{equation}
\end{lem}

\begin{proof}
Let $X,Y$ be jointly Gaussian with standard normal marginals and correlation $\rho$.
Put $g_0=\log h'$. The difference $D'=g_0(X)-g_0(Y)$ is symmetric.
For any $s\in\R$, evenness and convexity of $f$ give
\[
 \E f(D'+s)=\tfrac12\E[f(D'+s)+f(D'-s)]\ge\E f(D').
\]
This removes the shift $\tfrac12\log(c_i/c_j)$ in \eqref{eq:determinant-remainder}.

\stage{The correlation factor}
For an independent copy $X'$ of $X$ we claim
\begin{equation}\label{eq:correlation-factor}
\mathbb E f(g_0(X)-g_0(Y))\ge
(1-|\rho|)\mathbb E f(g_0(X)-g_0(X')).
\end{equation}
Let $F=\Psi\circ g_0$. It is square integrable since
\[
 \|F(X)\|^2=f(g_0(X))\le |g_0(X)|,\qquad
 g_0(X)=\log\varphi(X)+h(X),\qquad h(X)\sim\operatorname{Exp}(1).
\]
Expand $F-\E F(X)=\sum_{m\ge1}A_m H_m$ in orthonormal Gaussian
Hermite polynomials. Their generating function gives
\[
 \E e^{sX-s^2/2}e^{tY-t^2/2}=e^{\rho st}
 \quad\Longrightarrow\quad
 \E H_m(X)H_n(Y)=\Id_{\{m=n\}}\rho^m .
\]
Using \eqref{eq:squared-distance} we obtain
\[
 \begin{aligned}
 \E\|F(X)-F(Y)\|^2
 &=2\sum_{m\ge1}(1-\rho^m)\|A_m\|^2\\
 &\ge (1-|\rho|)\E\|F(X)-F(X')\|^2 .
 \end{aligned}
\]
This includes $\rho=\pm1$. For completeness, a scalar Gaussian $L^2$
function orthogonal to every polynomial has identically zero
Gaussian-weighted Laplace transform by analyticity. Fourier uniqueness
gives completeness, applied coordinatewise in a countable Hilbert basis.
Parseval and Cauchy--Schwarz justify the limit of the finite sums.

\stage{The independent pair}
Monotonicity follows from
\[
 g_0'(x)=h'(x)-x=\frac1{S(x)}\int_x^\infty(t-x)\varphi(t)\,dt>0 .
\]
Multiply $g_0(X)-g_0(X')$ by $\operatorname{sgn}(X-X')$. The quadratic
term from $\log\varphi$ has zero expectation by simultaneous negation.
For the remaining two independent exponentials,
\[
 \E|g_0(X)-g_0(X')|
 =\E|h(X)-h(X')|=2-2\E\min\{h(X),h(X')\}=1 .
\]
On $x>y$, the exponential of the negative difference is $h'(y)/h'(x)$.
Tonelli's theorem gives
\begin{equation}\label{eq:independent-pair}
\begin{aligned}
\mathbb E f(g_0(X)-g_0(X'))
&=\mathbb E e^{-|g_0(X)-g_0(X')|}\\
&=2\int_{\mathbb R}\frac{\varphi(y)^2}{S(y)}
       \int_y^\infty S(x)\,dx\,dy=2B_0 .
\end{aligned}
\end{equation}
The final equality uses $\int_y^\infty S(x)\,dx=\varphi(y)-yS(y)$
and oddness of $y\varphi(y)^2$. The factor $2$ cancels $1/2$ in
\eqref{eq:determinant-remainder}. Combining with \eqref{eq:correlation-factor} gives $\E\Gamma\ge B_0\cD$.

\stage{An explicit lower bound}
Take $Z\sim N(0,1/3)$ and $p(z)=2+2z+z^2$. Then
\[
 A:=\E\varphi(Z)=\frac{\sqrt3}{2\sqrt{2\pi}},\qquad
 B_0=\frac{\E[1/S(Z)]}{2\pi\sqrt3},\qquad
 \frac1S\ge2p-Sp^2,
\]
where the last inequality is $(1-Sp)^2\ge0$. Symmetry gives
$\E[Z^{2j}S(Z)]=\tfrac12\E Z^{2j}$. Integration by parts gives
\[
 \begin{aligned}
 \E[ZS(Z)]&=-A/3,\\
 \E[Z^3S(Z)]&=-2A/9-\tfrac13\E[Z^2\varphi(Z)]=-11A/36 .
 \end{aligned}
\]
Here $\E[Z^2\varphi(Z)]=A/4$. Substitution yields
$\E[2p(Z)]=14/3$ and $\E[S(Z)p(Z)^2]=7/2-35A/9$. Thus
\begin{equation}\label{eq:gaussian-constant}
B_0\ge\frac{7}{12\pi\sqrt3}+\frac{35}{36\pi\sqrt{2\pi}}
>\frac{1190455}{5168592}>\frac{23}{100},
\end{equation}
using $\pi<22/7$, $\sqrt3<26/15$ and $\sqrt{2\pi}<251/100$.
\end{proof}

\section{The discrete entropy estimate}

The continuous estimate $\cH\le d\log(N/d)$ leaves a gap when $r>0$.
We bound the excess over $\log M$ in terms of the same $\cD$ that
appears in Lemma~\ref{gaussian}.

\begin{lem}[Entropy bound]\label{entropy}
For every frame in Section 2,
\begin{equation}\label{eq:entropy-bound}
\mathcal H-\log M\le b_q\mathcal D,\qquad
b_q=\begin{cases}
2\log 2-1,&q=1,\\
2[(q+1)\log(1+1/q)-1],&q\ge2.
\end{cases}
\end{equation}
\end{lem}

Write $A_q=(q+1)\log(1+1/q)-1$. Ky \cite[Lemma 4.3]{ky} uses $A_q$
for a different penalty on $1/(q+1)\le c_i\le1/q$. Here $b_1=A_1$
and $b_q=2A_q$ for $q\ge2$. The estimate holds over the entire frame.

\begin{proof}
First take $q\ge2$. Put
\[
 b=b_q,\quad \alpha=\log(1+1/q),\quad
 \ell(u)=\log q+\alpha(u-q),\quad T_i=\sum_j t_{ij}.
\]
The line $\ell$ interpolates $\log$ at $q$ and $q+1$. Since
$\sum_i c_i T_i=N$ and $\sum_i c_i=d$,
\[
 \sum_i c_i\ell(T_i)=d\log q+r\alpha=\log M .
\]
We will prove the desired inequality one row at a time.

\stage{The row estimate}
The numbers $c_jt_{ij}$ form a probability distribution for fixed $i$.
Jensen's inequality gives
\begin{equation}\label{eq:row-estimate}
\begin{aligned}
&\sum_j c_jt_{ij}\,[\log(1/c_j)-b(1-\sqrt{t_{ij}})]\\
&\qquad\le\log\sum_j F_b(t_{ij}),\qquad
F_b(t)=t\,e^{-b(1-\sqrt t)} .
\end{aligned}
\end{equation}
We claim that the right side is at most $\ell(T_i)$.
If $T_i\notin(q,q+1)$, then
\[
 \log\sum_jF_b(t_{ij})\le\log T_i\le\ell(T_i),
\]
since $F_b(t)\le t$ on $[0,1]$ and $\log$ is concave.

If $T_i=q+\theta$, $0<\theta<1$, use the expansion
\[
 F_b(t)=e^{-b}\sum_{m\ge0}\frac{b^m}{m!}\,t^{1+m/2}.
\]
Every summand is convex. At fixed sum, moving two fractional entries
to an endpoint of their feasible segment cannot decrease the maximum.
Iteration leaves $q$ ones, one entry $\theta$ and zeros. Hence
\begin{equation}\label{eq:fractional-entry}
\sum_j F_b(t_{ij})\le q+\theta e^{-b(1-\sqrt\theta)}.
\end{equation}

\stage{The fractional entry}
To compare \eqref{eq:fractional-entry} with $e^{\ell(T_i)}=q e^{\alpha\theta}$, put
\[
 g(t)=\log\frac{q(e^{\alpha t}-1)}{t}
     =\log\left(q\alpha\int_0^1e^{\alpha tu}\,du\right).
\]
Hölder's inequality gives convexity. Since $g(1)=0$ and $g'(1)=A_q=b/2$,
\[
 g(\theta)\ge-\tfrac b2(1-\theta)\ge-b(1-\sqrt\theta).
\]
Exponentiation gives the required bound
\[
 q+\theta e^{-b(1-\sqrt\theta)}\le q e^{\alpha\theta}.
\]
The scalar comparison requires $b\ge2g'(1)$ by letting $\theta\uparrow1$,
so $b_q$ is optimal for this step. Summing \eqref{eq:row-estimate} with weights
$c_i$ proves $\cH-b\cD\le\log M$.

For the numerical constant, $A_q>0$ by integration and
$A_q'=\log(1+1/q)-1/q<0$. The series for $2\operatorname{artanh}(1/5)$
gives
\[
 \log(3/2)<2\left(\frac15+\frac{(1/5)^3}{3(1-1/25)}\right)=\frac{73}{180},
 \qquad A_q\le3\log(3/2)-1<\frac{13}{60}.
\]

\stage{The case $q=1$}
Put $a_i=1-c_i$. For $i\ne j$ the corresponding minor of $I-P\succeq0$
gives
\[
 |\rho_{ij}|\le\sqrt{\frac{a_ia_j}{c_ic_j}}
 \le\frac12\left(\frac{a_i}{c_i}+\frac{a_j}{c_j}\right).
\]
Since $\sum_{j\ne i}P_{ij}^2=c_i a_i$, symmetry yields
\[
 \begin{aligned}
 \cD&=\sum_{i\ne j}P_{ij}^2(1-|\rho_{ij}|)\\
 &\ge\sum_i c_i a_i-\sum_i\frac{a_i}{c_i}\sum_{j\ne i}P_{ij}^2
 =\sum_i a_i(2c_i-1).
 \end{aligned}
\]
For $c>0$, the function
\[
 \frac{-c\log c}{1-c}=\int_0^1\frac{c}{(1-t)c+t}\,dt
\]
is concave, with the continuous value at $c=1$. The tangent at $1/2$
gives for $0<c\le1$
\[
 -c\log c-(1-c)\log2\le(2\log2-1)(1-c)(2c-1).
\]
Sum over $i$ and use $\log M=(N-d)\log2$. This proves \eqref{eq:entropy-bound}
with $0<b_1=2\log2-1<13/30$, since $\log2<7/10$.
\end{proof}

\section{The global gap and the equality cases}

\begin{proof}[Proof of Theorem~\ref{minimum}]
By \eqref{eq:transport}, Jensen's inequality and Lemmas~\ref{gaussian}
and~\ref{entropy},
\begin{equation}\label{eq:global-gap}
\boxed{\ \eta\ge (B_0-b_q/2)\mathcal D\ge (B_0-13/60)\mathcal D\ge\mathcal D/75.\ }
\end{equation}
All summands in $\cD$ are nonnegative. Equality in \eqref{eq:minimum}
therefore implies
\[
 \cD=0\quad\Longrightarrow\quad
 |\rho_{ij}|\in\{0,1\}\quad\Longrightarrow\quad
 b_i=b_j\ \text{or}\ b_i\perp b_j .
\]
The last implication uses the common positive last coordinate of $b_i$.
Spanning gives exactly $d$ distinct rays. The row space of $B$ consists
of block-constant vectors and has dimension $d$, so it is the entire
block-constant space. Removing the diagonal gives $H=H_{\cA}$.

By \eqref{eq:affine-formulation}, equality now requires $\prod_a m_a=M$. A transfer
from a block of size $\ell$ to one of size $m$ changes the two factors by
\[
 (\ell-1)(m+1)-\ell m=\ell-m-1>0\qquad(\ell\ge m+2).
\]
Thus only balanced partitions maximize the product, and each attains
\eqref{eq:minimum}.
\end{proof}

\Needspace{11\baselineskip}
\section{Quantitative recovery of the blocks}

\begin{thm}[Recovery of the nearest minimizer]\label{recover}
If $\eta\le1/(15000N^2)$, the relation $i\sim j$ defined by
$|\rho_{ij}|\ge1/2$ is an equivalence relation whose classes form
a balanced partition $\cA$. Among all $L\in\cM$, the unique
space nearest to $H$ in projector distance is $H_{\cA}$, and
\begin{equation}\label{eq:projector-bound}
D(H)=\|P_H-P_{H_{\cA}}\|_F\le16\sqrt{2N}\,\eta .
\end{equation}
\end{thm}

\begin{proof}
By \eqref{eq:global-gap}, $\cD\le1/(200N^2)$. We first identify the
classes and prove balance, then bound the distance and prove uniqueness.

\stage{1. The correlation classes}
Write $i\sim j$ if $|\rho_{ij}|\ge1/2$. Since $c_i\ge1/N$,
\[
 i\sim j\quad\Longrightarrow\quad
 1-|\rho_{ij}|\le4N^2\cD\le1/50 .
\]
The minors involving the last coordinate in the Gram determinant give
\begin{equation}\label{eq:gram-minor}
\|b_i-b_j\|^2/N\le c_i c_j(1-\rho_{ij}^2).
\end{equation}
For $u\in[1/2,1]$ we have $1-u^2\le6u^2(1-u)$. A negative correlation
$\rho_{ij}\le-1/2$ would therefore imply
\[
 \frac{2}{N^2}\le\frac{\|b_i-b_j\|^2}{N}
 \le c_i c_j(1-\rho_{ij}^2)\le6\cD,
\]
a contradiction. Thus $i\sim j$ implies $\|v_i-v_j\|\le1/5$.
The triangle inequality gives transitivity.

Choose one representative per class. On unrelated pairs $1-|\rho_{ij}|>1/2$,
so the Gram matrix $G_{\rm rep}$ of the representatives satisfies
\[
 \|G_{\rm rep}-I\|_F^2\le2N^2\cD<1.
\]
The representatives are independent. There are at most $d$ classes.

\stage{2. Counting the classes}
Let $A$ be the orthogonal projector averaging within classes.
Write $m_a$ and $\bar b_a$ for their sizes and means, and $m=\min_a m_a$.
By \eqref{eq:gram-minor}, the within-class sum of squares satisfies
\[
 \begin{aligned}
 W&:=\tr\bigl(B(I-A)B^\top\bigr)
   =\sum_a\frac1{2m_a}\sum_{i,j\in a}\|b_i-b_j\|^2\\
  &\le\frac{3N\cD}{m}\le\frac3{200Nm}.
 \end{aligned}
\]
Hence $BAB^\top=I-B(I-A)B^\top\succ0$, so $\rank A\ge d$.
Since $\rank A$ counts the classes, Step~1 gives exactly $d$ classes.

\stage{3. Balance}
Let $S_0$ be the simplex of class means in projection coordinates.
Set $\delta=V(H)/|S_0|_k-1\ge0$. Writing $\bar B=[\bar b_a]$ gives
\[
 BAB^\top=\bar B\diag(m_a)\bar B^\top,\qquad
 (\det\bar B)^2=\frac{(k!|S_0|_k)^2}{N}.
\]
Taking determinants yields
\begin{equation}\label{eq:volume-ratio}
e^{2\eta}=(1+\delta)^2\frac{M}{\prod_a m_a}\det(BAB^\top),\qquad
\det(BAB^\top)\ge1-W.
\end{equation}
For the inequality multiply $1-\lambda$ over the eigenvalues of the
discarded positive semidefinite matrix, whose trace is $W$.

If a largest class has size $\ell\ge m+2$, put $u=1/(Nm)$. A single
transfer gives
\[
 \frac M{\prod_a m_a}\ge\frac{(\ell-1)(m+1)}{\ell m}
 =1+\frac{\ell-m-1}{\ell m}\ge1+u.
\]
Since $W\le3u/200$ and $u\le1$, \eqref{eq:volume-ratio} contradicts the hypothesis,
\[
 1+\frac{97u}{100}\le(1+u)(1-3u/200)\le e^{2\eta}
 \le1+4\eta\le1+\frac{u}{3750}.
\]
The classes are balanced.

\stage{4. Projector distance}
By \eqref{eq:volume-ratio},
\[
 \delta\le\frac{e^\eta}{\sqrt{1-W}}-1\le2\eta+W.
\]
The partial derivatives of the middle expression are at most $2$ and
$1$ on $0\le\eta\le1/1000$, $0\le W\le1/100$.

Write $b_i=\sum_j y_{ji}\bar b_j$ with $\sum_jy_{ji}=1$.
Adjoining $x_i$ to $S_0$ adds disjoint pyramids over its visible facets,
up to common boundaries. Their total relative volume is
$\sum_j(-y_{ji})_+\le\delta$. Averaging over class $a$ gives
\[
 \sum_{i\in a}y_{ji}=0\quad(j\ne a)
 \quad\Longrightarrow\quad
 \sum_{i\in a}\sum_{j\ne a}|y_{ji}|\le2m_a\delta .
\]
The matrix with columns $\sqrt{m_j}\bar b_j$ is a contraction since
$BAB^\top\preceq I$. Apply it to $e_j/\sqrt{m_j}-e_a/\sqrt{m_a}$
to get $\|\bar b_j-\bar b_a\|\le\sqrt{2/q}$. Thus
\[
 \begin{aligned}
 W&=\sum_a\sum_{i\in a}
      \left\|\sum_{j\ne a}y_{ji}(\bar b_j-\bar b_a)\right\|^2\\
  &\le\frac2q\sum_a(2m_a\delta)^2\le16N\delta^2,
 \end{aligned}
\]
using $m_a\le q+1$. Taking square roots and inserting the bound on
$\delta$ gives
\[
 \sqrt W\le8\sqrt N\,\eta+4\sqrt{NW}\sqrt W,\qquad
 4\sqrt{NW}\le4\sqrt{3/200}<1/2.
\]
The projectors $P$ and $A$ have equal rank and contain the same diagonal
direction. Hence
\[
 \|P_H-P_{H_{\cA}}\|_F^2=\|P-A\|_F^2=2W\le512N\eta^2 .
\]

\stage{5. Uniqueness of the nearest minimizer}
Let $\cA'$ be any other balanced partition, with averaging projector
$A'$. Some pair of indices lies in the same block of one partition
and in different blocks of the other. The corresponding entry is zero
in one projector and the reciprocal of a block size in the other. Thus
\[
 \|P_{H_{\cA}}-P_{H_{\cA'}}\|_F=\|A-A'\|_F\ge \frac1N .
\]
On the other hand, Step~4 gives
\[
 \|P_H-P_{H_{\cA}}\|_F\le16\sqrt{2N}\,\eta
 \le\frac{16\sqrt{2N}}{15000N^2}<\frac1{2N}.
\]
By the triangle inequality every other minimizer is farther from $H$
than $H_{\cA}$. This proves uniqueness and \eqref{eq:projector-bound}.
\end{proof}

\Needspace{9\baselineskip}
\section{Block coordinates and first variation}\label{sec:chart}

Fix $2\le d<N$ and a partition $\cA$ into $d$ nonempty blocks.
We allow unequal block sizes throughout the local analysis. The
reference volume and signed logarithmic change are
\[
 V(H_{\cA})=\frac1{k!}\sqrt{\frac{N}{\prod_a m_a}},
 \qquad \eta_{\cA}(H)=\log\frac{V(H)}{V(H_{\cA})}.
\]
Write $e_a$ and $f_i$ for the coordinate vectors in $\R^d$ and
$\R^N$, respectively. Let $Y_0$ have column $e_a$ for $i\in a$.
Set $D_m=\diag(m_a)$ and use the weighted inner product
\[
 \langle X,Y\rangle_m=\tr(X^\top D_m^{-1}Y),
 \qquad \|X\|_m=\|D_m^{-1/2}X\|_F .
\]

\begin{lem}[Barycentric coordinates]\label{chart}
An analytic chart at $H_{\cA}$ is given by
\begin{equation}\label{eq:chart}
 \cT_{\cA}=\{Z\in\R^{d\times N}: ZY_0^\top=0,\ \Id_d^\top Z=0\},
 \qquad H(Z)=\row(Y_0+Z)\cap U .
\end{equation}
For $E=H\oplus\R\Id_N$, put $T_E=Y_0P_EY_0^\top D_m^{-1}$.
The chart covers precisely the subspaces $H$ for which $T_E$ is
invertible, with inverse
\[
 Z=T_E^{-1}Y_0P_E-Y_0,\qquad P_E=P_H+\Id_N\Id_N^\top/N .
\]
The columns $y_i=e_a+z_i$ of $Y=Y_0+Z$ are the barycentric coordinates
of the projected vertices relative to their block means. Put
\[
 S=\conv\{e_a\}_{a=1}^d,\quad
 P_Y=\conv\{y_i\}_{i=1}^N,\quad
 \delta=\frac{|P_Y|_k}{|S|_k}-1,\quad
 L_0=D_m^{-1/2}ZZ^\top D_m^{-1/2}.
\]
Then $S\subset P_Y$ and, with $H=H(Z)$,
\begin{equation}\label{eq:block-identities}
 \begin{aligned}
 W&:=\tfrac12\|P_H-P_{H_{\cA}}\|_F^2
       =\tr[L_0(I+L_0)^{-1}],\\
 \eta_{\cA}&=\log(1+\delta)-\tfrac12\log\det(I+L_0).
 \end{aligned}
\end{equation}
\end{lem}

\begin{proof}
The columns in block $a$ average to $e_a$, so $S\subset P_Y$.
The free coordinates on this block are the $d-1$ zero-sum vectors
$(z_{ji})_{i\in a}$ with $j\ne a$. The remaining row is their negative
sum. Thus $\dim\cT_{\cA}=(d-1)(N-d)$.

For $Z\in\cT_{\cA}$ we have $YY_0^\top=D_m$ and
$\Id_d^\top Y=\Id_N^\top$. Thus $Y$ has full row rank and
$E=\row(Y)=H(Z)\oplus\R\Id_N$. In particular,
\[
 P_E=Y^\top(YY^\top)^{-1}Y,\qquad
 T_E=D_m(YY^\top)^{-1},\qquad Y_0P_E=T_EY .
\]
Hence $T_E$ is invertible and the proposed inverse recovers $Z$.

Conversely, suppose $T_E$ is invertible and set $Y=T_E^{-1}Y_0P_E$.
Its rows lie in $E$ and form a basis since $YY_0^\top D_m^{-1}=I$.
Write $\Id_N^\top=u^\top Y$. Taking block means, that is, multiplying
on the right by $Y_0^\top D_m^{-1}$, gives $u^\top=\Id_d^\top$.
Thus $Y-Y_0\in\cT_{\cA}$. Both maps are analytic in projector
coordinates, and $T_{E_0}=I$ at $E_0=\row(Y_0)$.

For the lifted orthonormal row basis $B$ of Section~2, let $\bar B$
be its matrix of block means. Then $T_E=D_m\bar B^\top\bar B$, so
$T_E$ is invertible exactly when $\bar B$ is. In this case $B=\bar B Y$
by the normalization of $Y$, and $BB^\top=I$ gives
\[
 Z=\bar B^{-1}B-Y_0,\qquad
 \bar B^\top\bar B=(YY^\top)^{-1}=(D_m+ZZ^\top)^{-1}.
\]
Thus the entries of $y_i$ sum to one and express $b_i$ in the basis
of lifted block means, which proves the barycentric interpretation.

For $A=Y_0^\top D_m^{-1}Y_0=P_{E_0}$,
\[
 \tr(P_E A)=\tr\bigl((YY^\top)^{-1}D_m\bigr)=\tr(I+L_0)^{-1}.
\]
Removing the common diagonal line preserves projector distance.
The simplex of block means has volume $\sqrt N|\det\bar B|/k!$.
Its ratio to $V(H_{\cA})$ is $\det(I+L_0)^{-1/2}$. The affine map from $S$ to that simplex preserves relative
volumes, giving the second identity.
\end{proof}

\subsection{A uniform one-sided expansion}

For each ordered pair of distinct blocks let $g_{aj}$ measure the
largest displacement of block $a$ across the facet opposite $e_j$,
\[
 g_{aj}(Z)=\max_{i\in a}(-z_{ji}),\qquad G(Z)=\sum_{a\ne j}g_{aj}(Z).
\]
Block sums give $0\le g_{aj}$ and
$-g_{aj}\le z_{ji}\le(m_a-1)g_{aj}$ for $i\in a$, $j\ne a$.
The zero column sums then give $|z_{ji}|\le(N-1)G$ for all entries.
In particular, $G$ vanishes only at zero.

\begin{lem}[Uniform first variation]\label{variation}
For $Z\in\cT_{\cA}$ and $0\le G=G(Z)\le(10N^5)^{-1}$,
\begin{equation}\label{eq:first-variation}
 |\delta-G|\le4N^5G^2,\qquad
 |\eta_{\cA}-G|\le5N^5G^2 .
\end{equation}
For $k=1$ one has $\delta=G$ in this range. Every block space is a
strict local minimum of $V$.
\end{lem}

\begin{proof}
When $k=1$ the two endpoints of the interval extend by $g_{12}$ and
$g_{21}$ in units of its original length. We estimate the hull volume for $k\ge2$.

\stage{Height over one facet}
Let $\mu_j$ be uniform probability on $F_j=S\cap\{v_j=0\}$. For
$v\in F_j$ set
\[
 h_j(v)=\max\{s\ge0:-se_j+(1+s)v\in P_Y\},\qquad
 \ell_j(v)=\sum_{a\ne j}g_{aj}v_a .
\]
Convexity fills the segment $0\le s\le h_j(v)$. In a convex
representation of $y=-se_j+(1+s)v$, let $u_a$ be the total weight
of block $a$. Then $|u_a-y_a|\le(N-1)G$. Columns of block $j$ have
positive $j$-coordinate, so
\[
 s\le\sum_{a\ne j}g_{aj}u_a\le G,\qquad
 |u_a-v_a|\le NG\quad(a\ne j),\qquad h_j(v)\le\ell_j(v)+NG^2 .
\]

For each $a\ne j$ choose a column attaining $-g_{aj}$ in row $j$.
Delete that row from the selected columns to form $U_j$. In any row
$b$ the diagonal error is bounded by $(N-1)\sum_{\ell\ne b}g_{b\ell}$,
and the off-diagonal errors by $(N-1)\sum_{a\ne b}g_{ab}$ in total.
The two sums involve disjoint pairs. For the maximum row-sum norm,
\[
 \|U_j-I\|_\infty\le(N-1)G,\qquad
 \|U_j^{-1}v_{-j}-v_{-j}\|_\infty\le\beta:=2(N-1)G .
\]
Consequently $w=U_j^{-1}v_{-j}$ is nonnegative wherever
$\min_{a\ne j}v_a\ge\beta$. The column sums of $U_j$ are $1+g_{aj}$.
Writing $u=\sum_{a\ne j}g_{aj}w_a$ gives
\[
 \Id^\top w=1-u,\qquad |u-\ell_j(v)|\le\beta G,\qquad
 h_j(v)\ge \frac{u}{1-u}\ge\ell_j(v)-2NG^2.
\]
Indeed $w/(1-u)$ gives convex weights on the selected columns.

\stage{Integrating the heights}
The excluded strip has probability at most $k(k-1)\beta$, since
$\mu_j(v_a<x)=1-(1-x)^{k-1}\le(k-1)x$ for $0\le x\le1$.
Both $h_j$ and $\ell_j$ lie in $[0,G]$. Relative to $|S|_k$, the volume
where only coordinate $j$ is negative is
\[
 I_j=k\int_{F_j}\int_0^{h_j(v)}(1+s)^{k-1}\,ds\,d\mu_j(v).
\]
Here $k$ is the facet-to-volume factor and $1+s$ dilates the
$k-1$ tangential directions. Using $\int v_a\,d\mu_j=1/k$ for
$a\ne j$ and $(1+s)^{k-1}-1\le2(k-1)s$ for $s\le G$, we obtain
\[
 \left|I_j-\sum_{a\ne j}g_{aj}\right|
 \le k\bigl[2N+2(N-1)k(k-1)+(k-1)\bigr]G^2 .
\]

\stage{Intersections of facets}
If $y_j=-s$ and $y_\ell=-t$ are both negative, then $s,t\le G$.
Adding $G$ to the remaining $d-2$ coordinates makes them nonnegative
with sum $1+s+t+(d-2)G$. In an affine chart omitting one of these
coordinates, the relative volume for this pair is at most
\[
 k(k-1)\int_0^G\!\int_0^G
       [1+s+t+(d-2)G]^{k-2}\,ds\,dt
 \le 2k(k-1)G^2 .
\]
The factor is $k!/(k-2)!$ from the two simplex volumes, and
$(1+dG)^{k-2}\le2$. Summing over facets and unordered pairs gives
\[
 |\delta-G|\le dk\bigl[2N+(k-1)+(2N-1)k(k-1)\bigr]G^2
 \le4N^5G^2 .
\]

\stage{The logarithmic excess}
For all $k$, the preceding bound gives $\delta\le 7G/5$.
The entry bound on $Z$ yields
\[
 0\le\delta-\log(1+\delta)\le\delta^2/2\le G^2,\qquad
 0\le\log\det(I+L_0)\le\tr L_0\le N^4G^2 .
\]
Equation~\eqref{eq:block-identities} proves the second estimate in
\eqref{eq:first-variation}. In particular, $\eta_{\cA}\ge G/2$,
which proves strict local minimality.
\end{proof}

The constants in \eqref{eq:first-variation} are uniform over the
partition and direction at fixed $N$. Sharpness below concerns the
linear term. The argument leaves open whether there are other
local minima.

\Needspace{8\baselineskip}
\section{Sharp stability and extremal directions}\label{sec:rays}

Let $H_t=H(Z(t))$ with $Z(0)=0$ and $Z(t)=tX+o(t)$ as $t\downarrow0$.
Continuity and positive homogeneity give $G(Z(t))=tG(X)+o(t)$.
The projector is right-differentiable by Lemma~\ref{chart}. Applying
\eqref{eq:first-variation} and \eqref{eq:block-identities} gives
\begin{equation}\label{eq:speeds}
 \left.\frac{d}{dt}\right|_{0+}\log V(H_t)=G(X),\qquad
 \frac12\left\|\left.\frac{d}{dt}\right|_{0+}P_{H_t}\right\|_F^2
 =\|X\|_m^2 .
\end{equation}
Indeed, $W=t^2\|X\|_m^2+o(t^2)$ since $L_0=O(t^2)$.
Thus the largest projector speed at unit logarithmic volume speed
is determined by the vertices of a polytope.

\subsection{The unit ball of the first variation}

Write $\Id_a$ for the indicator of block $a$ in $\R^N$. Let $\cR$ be the set of rank-one matrices, called \emph{atoms}, of the form
\begin{equation}\label{eq:atoms}
 R_{aji}=(e_j-e_a)(m_af_i-\Id_a)^\top,
 \qquad i\in a,\quad m_a\ge2,\quad j\ne a.
\end{equation}
The triple $(a,j,i)$ specifies a source, a destination and an index.
Set
\[
 C_{aj}=(m_a-1)(1+m_a/m_j),\qquad C=C_{\cA}=\max_{a\ne j}C_{aj},
 \qquad \cR_*=\{R_{aji}:C_{aj}=C\}.
\]

\begin{prop}[Vertices and edges]\label{atoms}
The unit ball $K=\{X\in\cT_{\cA}:G(X)\le1\}$ is the convex hull
of $\cR$. Its vertices are exactly the atoms, with
\[
 G(R_{aji})=1,\qquad
 \|R_{aji}\|_m^2=C_{aj},\qquad
 \|R_{aji}\|_F^2=2m_a(m_a-1).
\]
For $X=(x_{ji})$ with $G(X)=1$ a canonical convex representation is
\begin{equation}\label{eq:canonical}
 X=\sum_{a,j,i}\lambda_{aji}R_{aji},\qquad
 \lambda_{aji}=\frac{x_{ji}+g_{aj}(X)}{m_a}\ge0,\qquad
 \sum_{a,j,i}\lambda_{aji}=1 .
\end{equation}
Every two distinct atoms span a boundary edge except the opposite
pair with the same $(a,j)$ and $m_a=2$.
\end{prop}

\begin{proof}
The free rows in the proof of Lemma~\ref{chart} lie in complementary coordinate
spaces. On one such row of length $b\ge2$, the unit ball of the gauge
$x\mapsto\max_i(-x_i)$ is the centered simplex
\[
 \{x\in\R^b:\Id^\top x=0,\ x_i\ge-1\}
 =\conv\{b e_i-\Id:1\le i\le b\}.
\]
The gauge $G$ is the sum of these row gauges. For $G(X)=1$,
the mass of component $(a,j)$ in \eqref{eq:canonical} is
$\sum_{i\in a}\lambda_{aji}=g_{aj}(X)$. Its entry at $i$ in row $j$
is $m_a\lambda_{aji}-g_{aj}(X)=x_{ji}$. The zero column sums recover
row $a$ on that block. This proves \eqref{eq:canonical}. Each
component simplex contains zero, so scaling proves $K=\conv\cR$.
The norm identities follow from the two factors in \eqref{eq:atoms}.

A linear functional exposing one vertex of a component with value
one extends by zero on the other components. For two different
components the sum of their exposing functionals exposes the joining
segment. Within a component of dimension at least two, any two
vertices span a simplex edge, exposed in the same way. In dimension
one the segment passes through the interior point zero of $K$.
\end{proof}

\subsection{Equality and the sharp constant}\label{sub:sharp}

For $Z\ne0$ put $X=Z/G(Z)$ and define the \emph{tangent loss} by
\[
 \Delta(X)=C-\|X\|_m^2 .
\]
For any convex representation $X=\sum_R\lambda_RR$, expanding the
squared norms gives
\begin{equation}\label{eq:variance-identity}
 \begin{aligned}
 \Delta(X)
 &=\sum_R\lambda_R(C-\|R\|_m^2)+\sum_R\lambda_R\|R-X\|_m^2\\
 &=\sum_R\lambda_R(C-\|R\|_m^2)
       +\tfrac12\sum_{R,S}\lambda_R\lambda_S\|R-S\|_m^2 .
 \end{aligned}
\end{equation}
Both sums in the first line are nonnegative. They vanish together
precisely when $X$ is a single maximizing atom.

\begin{thm}[Sharp one-sided directions]\label{rays}
For any partition with $2\le d<N$, write $m=\max_a m_a$ and
$s=\min_a m_a$. Then $C_{\cA}=(m-1)(1+m/s)$. The sharp tangent
rays are the positive multiples of $R_{aji}$ with $m_a=m$ and
$m_j=s$. More precisely, along any sequence $H=H(Z)\to H_{\cA}$
with $H\ne H_{\cA}$,
\begin{equation}\label{eq:extremal-rays}
 \frac{\|P_H-P_{H_{\cA}}\|_F}{\eta_{\cA}}
 \longrightarrow\sqrt{2C_{\cA}}
 \quad\Longleftrightarrow\quad
 \dist_F\bigl(Z/G(Z),\cR_*\bigr)\longrightarrow0 .
\end{equation}
\end{thm}

\begin{proof}
For $m_a\ge2$, $C_{aj}$ increases strictly with $m_a$ and decreases
strictly with $m_j$. For uniform blocks all ordered pairs qualify.
By \eqref{eq:variance-identity}, $\tr L_0=G^2\|X\|_m^2\le CG^2$.
Equations~\eqref{eq:block-identities} and~\eqref{eq:first-variation}
therefore give, uniformly in $X$,
\[
 W=G^2\|X\|_m^2+O_N(G^4),\qquad
 \frac{W}{\eta_{\cA}^2}=C-\Delta(X)+O_N(G).
\]
On the compact boundary $\partial K$ the zero set of $\Delta$ is
$\cR_*$. This proves both implications. The chart realizes each
direction by $Z=tR$ for $R\in\cR_*$ and $t>0$.
\end{proof}

The sign matters since $G(-R_{aji})=m_a-1$. For $m_a>2$ the opposite
direction loses extremality upon normalization. A sequence in
\eqref{eq:extremal-rays} may alternate among several sharp rays.

\Needspace{10\baselineskip}
\begin{thm}[Sharp stability at the minimum]\label{sharp}
For $2\le d<N$ the optimal asymptotic ratio is
\begin{equation}\label{eq:stability}
 \limsup_{\eta(H)\downarrow0,\ \eta(H)>0}\frac{D(H)}{\eta(H)}
 =\sqrt{2C_{\cA}},\qquad
 C_{\cA}=\begin{cases}
  2(q-1),&r=0,\\
  2q+1,&r>0,
 \end{cases}
\end{equation}
where $\cA$ is any balanced partition.
\end{thm}

\begin{proof}
As $\eta(H)\to0$, Theorem~\ref{recover} gives $D(H)\to0$ and
identifies a unique nearest minimizer $H_{\cA}$ for all sufficiently
small excess. Since $\eta=\eta_{\cA}$ and the minimizing family is
finite, the uniform estimate in the proof of Theorem~\ref{rays} gives
the upper bound. Along a maximizing ray at any fixed minimizer, that
minimizer remains nearest for small $t>0$ by finiteness, giving
equality in the limit. The balanced sizes give \eqref{eq:stability}.
\end{proof}

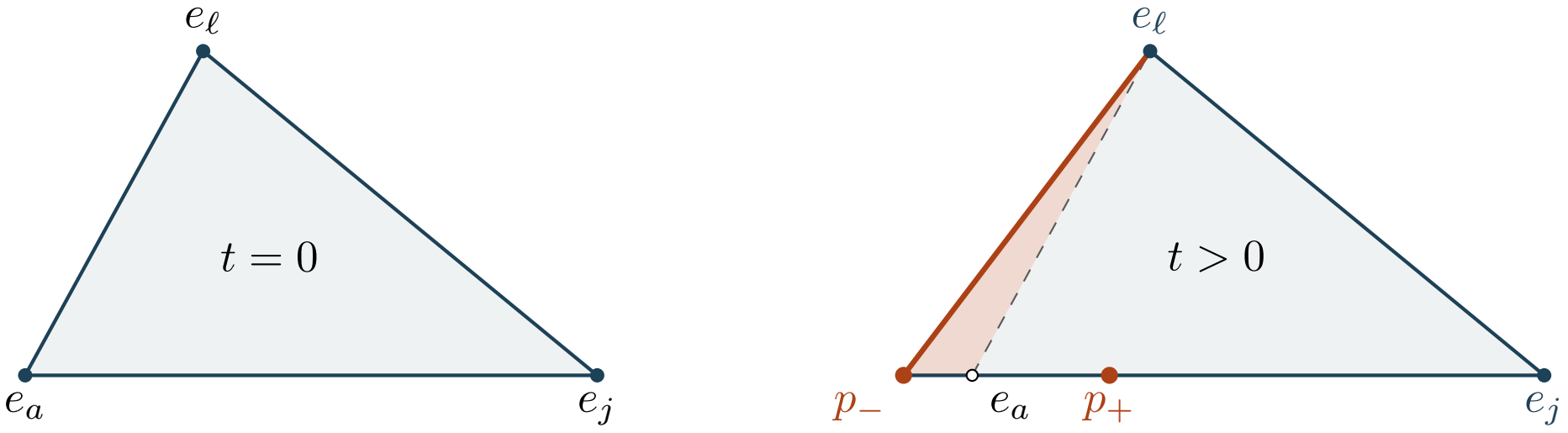
\begin{figure}[htbp]
\centering
\begin{tikzpicture}[x=1cm,y=1cm,font=\small,line join=round]
\begin{scope}
 \fill[ink!7] (0,0)--(4.5,0)--(1.4,2.55)--cycle;
 \draw[ink,thick] (0,0)--(4.5,0)--(1.4,2.55)--cycle;
 \foreach \x/\y in {0/0,4.5/0,1.4/2.55}{\fill[ink] (\x,\y) circle[radius=1.6pt];}
 \node[below] at (0,0) {$e_a$};
 \node[below] at (4.5,0) {$e_j$};
 \node[above] at (1.4,2.55) {$e_\ell$};
 \node at (1.92,0.93) {$t=0$};
\end{scope}
\begin{scope}[shift={(7.45,0)}]
 \fill[ink!7] (0,0)--(4.5,0)--(1.4,2.55)--cycle;
 \fill[accent!20] (-.54,0)--(0,0)--(1.4,2.55)--cycle;
 \draw[black!65,dashed] (0,0)--(1.4,2.55);
 \draw[ink,thick] (-.54,0)--(4.5,0)--(1.4,2.55)--cycle;
 \draw[accent,very thick] (-.54,0)--(1.4,2.55);
 \fill[ink] (4.5,0) circle[radius=1.6pt] node[below] {$e_j$};
 \fill[ink] (1.4,2.55) circle[radius=1.6pt] node[above] {$e_\ell$};
 \draw[fill=white] (0,0) circle[radius=1.25pt] node[below right] {$e_a$};
 \fill[accent] (-.54,0) circle[radius=1.9pt] node[below left] {$p_-$};
 \fill[accent] (1.08,0) circle[radius=1.9pt] node[below] {$p_+$};
 \node at (1.92,0.93) {$t>0$};
\end{scope}
\end{tikzpicture}
\caption{An extremizing perturbation for block sizes $3,2,2$, in affine coordinates
before whitening. With $u=e_j-e_a$, two copies move to $p_-=e_a-tu$ and one
to $p_+=e_a+2tu$. Their mean stays at the open circle. The narrow triangle on
the left of the dashed edge adds a fraction $t$ of the initial area.}
\label{fig:ray}
\end{figure}

\stage{An attaining family}
Fix $R=R_{aji}\in\cR_*$ and put $u=e_j-e_a$. For $Z=tR$,
$0<t<1/m_a$, only the copies of $e_a$ move. Their new locations are
\[
 p_-=e_a-tu\quad(m_a-1\text{ copies}),\qquad
 p_+=e_a+(m_a-1)tu\quad(1\text{ copy}).
\]
The mean stays at $e_a$. Since $p_+\in[p_-,e_j]$, the hull is a
simplex with $\delta=t$, as illustrated in Figure~\ref{fig:ray}.
Now $L_0$ has rank one and trace $Ct^2$, so
\begin{equation}\label{eq:ray-values}
 \eta_{\cA}=\log(1+t)-\tfrac12\log(1+Ct^2),\qquad
 \|P_{H(tR)}-P_{H_{\cA}}\|_F^2=\frac{2Ct^2}{1+Ct^2}.
\end{equation}

For $k=1$ and even $N\ge4$, \eqref{eq:stability} gives $\sqrt{2(N-2)}$.
Thus the order $\sqrt N$ in \eqref{eq:projector-bound} cannot be
reduced uniformly in $k$.

\Needspace{10\baselineskip}
\section{Distance to the sharp directions}\label{sec:modulus}

Theorem~\ref{rays} characterizes sharpness by convergence to $\cR_*$.
We now determine the largest possible distance under a loss constraint. Write
\begin{equation}\label{eq:omega}
 \omega_\nu(\varepsilon)=
 \max_{\substack{G(X)=1\\ \Delta(X)\le\varepsilon}}
      \dist_\nu(X,\cR_*),\qquad \nu\in\{m,F\}.
\end{equation}
Here $\dist_\nu$ is induced by $\|\cdot\|_\nu$ on $\cT_{\cA}$.
If $(d-1)(N-d)=1$, the partition is $(2,1)$ up to relabeling.
Both endpoints of $K$ maximize, so $\omega_m=\omega_F=0$.
For the rest of this section assume $(d-1)(N-d)\ge2$.

Define the atom separation, the gap below the top squared norm and
a sufficient loss threshold by
\begin{equation}\label{eq:threshold}
 \sigma^2=\min_{\substack{R,S\in\cR\\R\ne S}}\|R-S\|_m^2,\qquad
 \gamma=\min_{S\in\cR\setminus\cR_*}(C-\|S\|_m^2),\qquad
 \varepsilon_0=\min\{\sigma^2/4,\gamma/2\},
\end{equation}
with $\gamma=+\infty$ if all atoms maximize. For $\Delta<\gamma$,
the first line of \eqref{eq:variance-identity} gives
\[
 \sum_{R\in\cR_*}\lambda_R\ge1-\Delta/\gamma,\qquad
 \dist_m(X,\cR_*)^2\le\frac{\Delta}{1-\Delta/\gamma}.
\]
This gives a square-root estimate. The actual order is linear.

\subsection{An exact formula over edges}

Let $\mathcal E$ consist of the ordered pairs $(R,S)$ with
$R\in\cR_*$, $S\in\cR\setminus\{R\}$ and $[R,S]\subset\partial K$.
For such a pair set
\begin{equation}\label{eq:edge-coeff}
 \begin{aligned}
 a_{RS}&=2(C-\langle R,S\rangle_m)
        =C-\|S\|_m^2+\|S-R\|_m^2,\\
 \alpha_\nu(R,S)&=\frac{\|S-R\|_\nu}{a_{RS}},
 &\kappa_\nu&=\max_{(R,S)\in\mathcal E}\alpha_\nu(R,S).
 \end{aligned}
\end{equation}
In particular $0<\alpha_m(R,S)\le1/\sigma$. For $0\le\varepsilon<
\varepsilon_0$ write
\[
 B_\kappa(\varepsilon)=\frac{2\kappa\varepsilon}
 {1+\sqrt{1-4\kappa^2\varepsilon}}\qquad (0<\kappa\le1/\sigma).
\]

\begin{thm}[Exact distance at small loss]\label{modulus}
If $(d-1)(N-d)\ge2$ and
$0\le\varepsilon<\varepsilon_0$, then
\begin{equation}\label{eq:edge-modulus}
 \boxed{\displaystyle
 \omega_\nu(\varepsilon)=
 \max_{(R,S)\in\mathcal E}
 \frac{2\alpha_\nu(R,S)\varepsilon}
      {1+\sqrt{1-4\alpha_m(R,S)^2\varepsilon}},
 \qquad \nu\in\{m,F\}.}
\end{equation}
Each maximum is attained on one boundary edge at loss
$\varepsilon$. In particular,
\begin{equation}\label{eq:two-moduli}
 \omega_m(\varepsilon)=B_{\kappa_m}(\varepsilon),\qquad
 \omega_F(\varepsilon)\le\frac{\kappa_F}{\kappa_m}B_{\kappa_m}(\varepsilon).
\end{equation}
For positive $\varepsilon$ equality in the second formula holds exactly
when one edge maximizes both coefficients. The optimal leading
constants are
\begin{equation}\label{eq:leading}
 \lim_{\varepsilon\downarrow0}\frac{\omega_\nu(\varepsilon)}{\varepsilon}
 =\limsup_{\substack{G(X)=1\\0<\Delta(X)\to0}}
       \frac{\dist_\nu(X,\cR_*)}{\Delta(X)}=\kappa_\nu .
\end{equation}
\end{thm}

Two facts yield the formula. A single atom remains nearest in both
norms when its weight exceeds one half and the loss is small. Near
this atom, concavity of the loss bounds every convex mixture by the
points of prescribed loss on the incident edges.

\begin{lem}[Recovering the nearest atom]\label{nearest}
If $G(X)=1$ and $\Delta(X)<\varepsilon_0$, every convex
representation of $X$ by atoms has a unique coefficient $\lambda_R>1/2$.
Its atom $R$ belongs to $\cR_*$ and is the unique nearest maximizing
atom in both norms.
\end{lem}

\begin{proof}
The second line of \eqref{eq:variance-identity} gives
\[
 \Delta\ge\frac{\sigma^2}{2}\left(1-\sum_S\lambda_S^2\right)
 \ge\frac{\sigma^2}{2}(1-\max_S\lambda_S).
\]
Thus some $\lambda_R>1/2$. A nonmaximizing $R$ would give
$\Delta\ge\lambda_R\gamma>\gamma/2$. Write $p=1-\lambda_R$ and
$h=X-R$. If $p=0$ the claim is immediate. Otherwise,
\begin{equation}\label{eq:majority}
 \Delta\ge(1-p)\sum_{S\ne R}\lambda_S\|S-R\|_m^2
 \ge\frac{1-p}{p}\|h\|_m^2 .
\end{equation}
Thus $\|h\|_m<\sigma/2$, proving uniqueness in the weighted norm.

\stage{The ordinary Frobenius norm}
For any $T\in\cR_*\setminus\{R\}$ and $S\in\cR$ we claim that
\begin{equation}\label{eq:halfspace}
 \langle S,T-R\rangle_F\le\tfrac12\|T-R\|_F^2 .
\end{equation}
All maximizing atoms have source size $m=\max_a m_a$ and squared
Frobenius norm $2m(m-1)$. Atoms with distinct sources are orthogonal.
If $R,T$ have different sources, $S$ is orthogonal to at least one
of them and Cauchy--Schwarz proves \eqref{eq:halfspace}. If they have
the same source, only $S$ with that source need be considered.

For two distinct atoms of this common source, \eqref{eq:atoms} gives
the squared distances
\[
 \begin{array}{@{}lccc@{}}
 \toprule
 \text{What changes}&\text{Destination only}&\text{Index only}&\text{Both}\\
 \midrule
 \text{Squared distance}&2m(m-1)&4m^2&4m^2-2m\\
 \bottomrule
 \end{array}
\]
By expanding squares, \eqref{eq:halfspace} is equivalent to
\[
 \|S-R\|_F^2\le\|S-T\|_F^2+\|T-R\|_F^2 .
\]
This holds for repetitions and for three equal distinguished indices.
Otherwise at least two of the three pairs differ in index. The sum
of any two squared distances is at least
$(4m^2-2m)+2m(m-1)\ge4m^2$, proving the claim.

Finally $\langle R,T-R\rangle_F=-\|T-R\|_F^2/2$. Averaging
\eqref{eq:halfspace} over the other atoms yields
\[
 \|X-T\|_F^2-\|X-R\|_F^2
 =2\langle X,R-T\rangle_F
 \ge(2\lambda_R-1)\|R-T\|_F^2>0 .\qedhere
\]
\end{proof}

\begin{proof}[Proof of Theorem~\ref{modulus}]
For $\varepsilon=0$ the conclusion follows from
\eqref{eq:variance-identity}. Fix $0<\varepsilon<\varepsilon_0$.

\stage{The point of prescribed loss on an edge}
For $(R,S)\in\mathcal E$, put $b_{RS}=\|S-R\|_m^2$. Along the edge
the loss is exactly
\begin{equation}\label{eq:edge-loss}
 \Delta(R+t(S-R))=a_{RS}t-b_{RS}t^2 .
\end{equation}
Since $a_{RS}\ge b_{RS}\ge\sigma^2$, this is increasing on
$[0,1/2]$ and its midpoint value is at least $\sigma^2/4$.
The unique parameter giving loss $\varepsilon$ on this half-edge is
\[
 t_S=\frac{2\varepsilon}
 {a_{RS}+\sqrt{a_{RS}^2-4b_{RS}\varepsilon}}<\tfrac12,\qquad
 Y_S=R+t_S(S-R).
\]
Since $1-t_S>1/2$, Lemma~\ref{nearest} makes $R$ nearest to $Y_S$ in
both norms. The distance
$t_S\|S-R\|_\nu$ is exactly the corresponding term in
\eqref{eq:edge-modulus}. This gives the lower bound.

\stage{Why a mixture cannot do better}
Take any $X$ in \eqref{eq:omega} and use Lemma~\ref{nearest} to select
$R$. If $X=R$ there is nothing to prove. Every positive-weight atom
in \eqref{eq:canonical} lies in a common supporting face of $K$ at
$X$, since a supporting functional attains its maximum at their
average. Hence each $S\ne R$ of positive weight gives an admissible
pair $(R,S)$. In the following sums use just these $S$. Write
\[
 h=X-R=\sum_S\lambda_S(S-R),\qquad
 p=\sum_S\lambda_S<\tfrac12,\qquad A_1=\sum_S\lambda_S a_{RS}.
\]
For $0\le u\le1$,
\[
 \Delta(R+uh)=u A_1-u^2\|h\|_m^2,\qquad
 \|h\|_m^2\le p\sum_S\lambda_S b_{RS}\le p A_1 .
\]
Thus the loss increases strictly from $R$ to $X$. Now put
$z=\sum_S\lambda_S/t_S$. If $z>1$, then
\[
 R+\frac{h}{z}=\sum_S\frac{\lambda_S}{z t_S}\,Y_S .
\]
By concavity of $C-\|\cdot\|_m^2$ this point has loss at least
$\varepsilon$. Strict increase along the segment gives loss less than
$\Delta(X)\le\varepsilon$, a contradiction. Hence $z\le1$ and
\[
 X=(1-z)R+\sum_S\frac{\lambda_S}{t_S}\,Y_S,\qquad
 \|X-R\|_\nu\le\max_S\|Y_S-R\|_\nu .
\]
This proves the reverse bound and the edge formula.

The weighted expression increases with $\alpha_m$. The Frobenius
expression increases strictly with both coefficients for
$\varepsilon>0$. This proves \eqref{eq:two-moduli} and its equality
criterion. Expanding the finite maximum gives
$\omega_\nu(\varepsilon)=\kappa_\nu\varepsilon+O_{\cA}(\varepsilon^2)$.
Taking $t\downarrow0$ on an edge maximizing $\alpha_\nu$ proves the
second equality in \eqref{eq:leading}.
\end{proof}

For $\Delta=\Delta(X)<\varepsilon_0$, the selected atom satisfies
\[
 \|X-R\|_\nu\le\omega_\nu(\Delta)
 \le\frac{2\kappa_\nu\Delta}{1+\sqrt{1-4\Delta/\sigma^2}}.
\]
The estimates use \eqref{eq:threshold} only as a sufficient threshold.

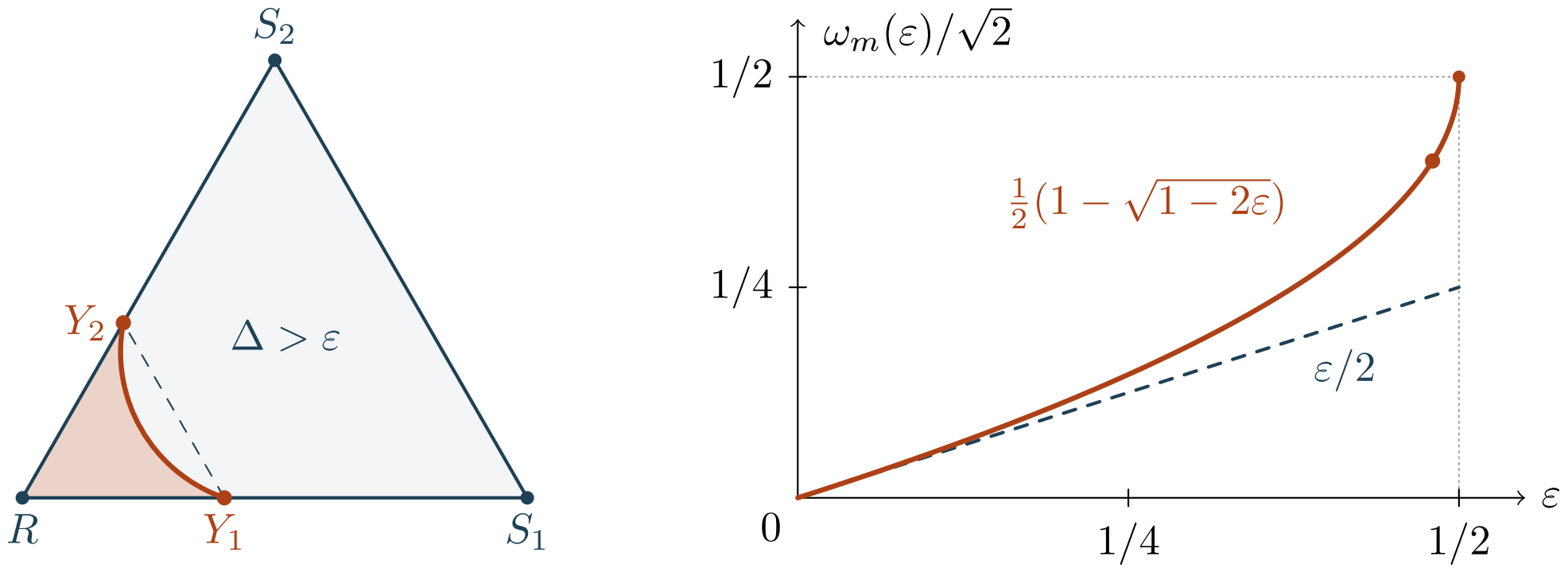
\begin{figure}[htbp]
\centering
\begin{tikzpicture}[font=\small,line join=round,line cap=round]
 \coordinate (O) at (0,0);
 \coordinate (A) at (4.2,0);
 \coordinate (B) at (2.1,3.637307);
 \coordinate (D) at (1.68,0);
 \coordinate (E) at (.84,1.454923);
 \fill[ink!5] (O)--(A)--(B)--cycle;
 \fill[accent!23] (O)--(D) arc[start angle=-109.106605,
        end angle=-190.893395,radius=1.283121cm]--cycle;
 \draw[ink,thick] (O)--(A)--(B)--cycle;
 \draw[ink,dashed] (D)--(E);
 \draw[accent,very thick] (D) arc[start angle=-109.106605,
        end angle=-190.893395,radius=1.283121cm];
 \node[ink] at (2.19,1.35) {$\Delta>\varepsilon$};
 \fill[ink] (O) circle (1.6pt) node[below] {$R$};
 \fill[ink] (A) circle (1.6pt) node[below] {$S_1$};
 \fill[ink] (B) circle (1.6pt) node[above] {$S_2$};
 \fill[accent] (D) circle (1.8pt) node[below] {$Y_1$};
 \fill[accent] (E) circle (1.8pt) node[left] {$Y_2$};
 \begin{scope}[shift={(6.45,0)}]
  \draw[black!35,densely dotted] (0,3.5)--(5.5,3.5)--(5.5,0);
  \draw[->] (0,0)--(6.05,0) node[right] {$\varepsilon$};
  \draw[->] (0,0)--(0,3.98);
  \node[anchor=west] at (.08,3.88) {$\omega_m(\varepsilon)/\sqrt2$};
  \draw[ink,dashed,thick] (0,0)--(5.5,1.75);
  \node[ink] at (4.55,1.06) {$\varepsilon/2$};
  \draw[accent,very thick,domain=0:.5,samples=70,variable=\t]
       plot ({22*\t*(1-\t)},{7*\t});
  \node[accent] at (2.9,2.45) {$\tfrac12(1-\sqrt{1-2\varepsilon})$};
  \fill[accent] (5.28,2.8) circle (1.8pt);
  \fill[accent] (5.5,3.5) circle (1.5pt);
  \node[below left] at (0,0) {$0$};
  \draw (2.75,.07)--(2.75,-.07) node[below] {$1/4$};
  \draw (5.5,.07)--(5.5,-.07) node[below] {$1/2$};
  \draw (.07,1.75)--(-.07,1.75) node[left] {$1/4$};
  \draw (.07,3.5)--(-.07,3.5) node[left] {$1/2$};
 \end{scope}
\end{tikzpicture}
\caption{Four blocks of size two. Fixing the source and index gives
three destinations and an equilateral face of $K$. At loss
$\varepsilon=12/25$ the shaded region near $R$ lies inside
$\conv\{R,Y_1,Y_2\}$. Both edge points attain the bound. The dot on
the right marks this loss on the exact curve, with its tangent at
zero drawn dashed.}
\label{fig:edge}
\end{figure}

Figure~\ref{fig:edge} illustrates the bound when the four block sizes
are all two. For a fixed source and index, the three atoms
$R,S_1,S_2$ have squared weighted norm $2$ and pairwise inner product
$1$. Their triangle is a face by the exposing functionals of
Proposition~\ref{atoms}. In coordinates $X=(1-x-y)R+xS_1+yS_2$,
\[
 \Delta(X)=2(x+y-x^2-xy-y^2),\qquad
 \Delta(R+t(S_i-R))=2t(1-t).
\]
At $\varepsilon=12/25$ the smaller root is $t=2/5$. These edges
have minimum length, so both attain the weighted modulus.

\subsection{From tangent loss to projection distances}\label{sub:scale}

For the normalized speed $\rho=\|X\|_m/\sqrt C$ one has
$\Delta=C(1-\rho^2)$. Thus the sharp leading coefficient with
respect to $1-\rho$ is $2C\kappa_\nu$. At a positive displacement
$G=G(Z)$, the normalization of the projector distance matters.

\stage{Normalization by the first variation}
With $X=Z/G$ and $W$ as in \eqref{eq:block-identities}, put
$\widehat\Delta=C-W/G^2$. Then
\begin{equation}\label{eq:projector-loss}
 0\le\widehat\Delta-\Delta
 =\frac{\tr[L_0^2(I+L_0)^{-1}]}{G^2}
 \le C^2G^2,
\end{equation}
since $\tr L_0=G^2\|X\|_m^2\le CG^2$. Consequently
$\dist_\nu(X,\cR_*)\le\omega_\nu(\widehat\Delta)$ whenever
$\widehat\Delta<\varepsilon_0$.

\stage{Normalization by the logarithmic excess}
Write
\[
 Q=\frac{\|P_H-P_{H_{\cA}}\|_F}{\eta_{\cA}},\qquad
 E=C-Q^2/2,\qquad B_N=5N^5.
\]
For $0<G\le(10N^5)^{-1}$ we have
$\eta_{\cA}/G=1+e$ with $|e|\le B_N G\le1/2$ by
\eqref{eq:first-variation}. Since $W/G^2\le C$ and
$|(1+e)^{-2}-1|\le10|e|$, \eqref{eq:projector-loss} yields
\begin{equation}\label{eq:conversion}
 |E-\Delta|\le 10CB_NG+C^2G^2 .
\end{equation}
Thus $E+10CB_NG+C^2G^2$ is also an admissible upper bound on the loss
whenever it lies below $\varepsilon_0$. The linear correction has
a geometric origin. On a maximizing ray, \eqref{eq:ray-values} gives
\[
 Q(t)=\sqrt{2C}\left(1+\frac{1+C}{2}t+O(t^2)\right).
\]
Here $\Delta=0$ while $E<0$ for small $t>0$. The sharp limiting
ratio can therefore be exceeded at positive scale.

\Needspace{11\baselineskip}
\begin{cor}[Recovery from volume and projector distance]\label{geometric}
Let $(d-1)(N-d)\ge2$ and suppose
\[
 0<\eta=\eta(H)\le\min\{(15000N^2)^{-1},(30N^6)^{-1}\}.
\]
Let $H_{\cA}$ be the unique nearest minimizer recovered by
Theorem~\ref{recover} and let $X=Z/G(Z)$ be the direction in its
chart. With $C=C_{\cA}$ put
\[
 L=C-\frac{D(H)^2}{2\eta^2}+20CB_N\eta+4C^2\eta^2 .
\]
Then $0\le\Delta(X)\le L$. If $L<\varepsilon_0$, the largest
coefficient in \eqref{eq:canonical} identifies a unique nearest
$R\in\cR_*$ in both norms, and $\|X-R\|_\nu\le\omega_\nu(L)$.
\end{cor}

\begin{proof}
The recovered means are affinely independent by the proof of
Theorem~\ref{recover}, so the inverse in Lemma~\ref{chart} applies.
The projector and pyramid bounds in Section~8 give
\[
 W\le256N\eta^2,\quad \delta\le2\eta+W\le3\eta,\quad
 G\le\sum_i\sum_j(-y_{ji})_+\le N\delta\le(10N^5)^{-1}.
\]
Indeed, each $g_{aj}$ is at most the sum of the negative parts of
row $j$ over block $a$. Now \eqref{eq:first-variation} gives
$G\le2\eta_{\cA}=2\eta$. By Theorem~\ref{recover},
$\|P_H-P_{H_{\cA}}\|_F=D(H)$, so $Q=D(H)/\eta$.
Substituting into \eqref{eq:conversion} gives $\Delta(X)\le L$.
Apply Lemma~\ref{nearest} and Theorem~\ref{modulus}.
\end{proof}

\Needspace{10\baselineskip}
\section{Sharp constants from the block sizes}\label{sec:constants}

Permutations preserving the partition act transitively on $\cR_*$.
Fix $R=R_{aji}\in\cR_*$ and write $m=m_a$, $s=m_j$,
$c(b,p)=(b-1)(1+b/p)$, so $C=c(m,s)$.

Atoms of different sources have disjoint column supports. For a common
source the rank-one factors in \eqref{eq:atoms} give
\begin{equation}\label{eq:gram-atoms}
 \begin{aligned}
 \langle R_{aji},R_{a\ell h}\rangle_m
   &=(m^2\Id_{\{i=h\}}-m)
          \left(\frac1m+\frac{\Id_{\{j=\ell\}}}{s}\right),\\
 \langle R_{aji},R_{a\ell h}\rangle_F
   &=(m^2\Id_{\{i=h\}}-m)(1+\Id_{\{j=\ell\}}).
 \end{aligned}
\end{equation}
Equations~\eqref{eq:edge-coeff} and~\eqref{eq:gram-atoms} give
Table~\ref{tab:pairs}. For instance, changing only the destination to a
block of size $p$ gives
\[
 a_{RS}=\frac{2m(m-1)}s,\quad
 \|S-R\|_m^2=m(m-1)(1/s+1/p),\quad
 \|S-R\|_F^2=2m(m-1).
\]

\begin{table}[htbp]
\centering
\caption{Squared edge coefficients at $R_{aji}$. In rows 2--4, $p$ is the
destination size of the second atom. Row 4 uses a different source of
size $b$. Include only feasible pairs.}
\label{tab:pairs}
\small
\setlength{\tabcolsep}{5pt}
\renewcommand{\arraystretch}{2.1}
\begin{tabular}{@{}clccc@{}}
\toprule
 &Change from $R$&Condition&$\alpha_m^2$&$\alpha_F^2$\\
\midrule
1&Index only&$m\ge3$&
 $\dfrac{s}{2m(m+s)}$&$\dfrac{s^2}{(m+s)^2}$\\
2&Destination only&$d\ge3$&
 $\dfrac{s(s+p)}{4m(m-1)p}$&$\dfrac{s^2}{2m(m-1)}$\\
3&Destination and index&$d\ge3$&
 $\dfrac{C+c(m,p)+2}{4(C+1)^2}$&$\dfrac{m(2m-1)}{2(C+1)^2}$\\
4&Source&$b\ge2$&
 $\dfrac{C+c(b,p)}{4C^2}$&$\dfrac{m(m-1)+b(b-1)}{2C^2}$\\
\bottomrule
\end{tabular}
\end{table}

The column maxima give $\kappa_m^2,\kappa_F^2$. For
$\omega_F$, evaluate \eqref{eq:edge-modulus} row by row.

\begin{exmp}[Different maximizing edges]\label{ex:unbalanced}
For two unbalanced partitions, Table~\ref{tab:pairs} gives
\[
 \begin{array}{@{}ccccc@{}}
 \toprule
 \text{Sizes}&C&\kappa_m^2&\kappa_F^2&
     \text{Maximizing rows }(m,F)\\
 \midrule
 (5,1,1)&24&1/40&9/250&(2,3)\\
 (6,4,1)&35&1/84&11/432&(1,3)\\
 \bottomrule
 \end{array}
\]
For $0<\varepsilon<\varepsilon_0$ both examples give strict
inequality in \eqref{eq:two-moduli}, despite equality of the
derivatives at zero.
\end{exmp}

\Needspace{10\baselineskip}
\subsection{Balanced partitions}

\begin{cor}[Closed formulas at the global minimizers]\label{balanced}
Let $N=qd+r$, $0\le r<d<N$, and let $\cA$ be balanced.
The sharp coefficients are given in Table~\ref{tab:balanced}.
Except for $(2,1)$, the two moduli satisfy
\begin{equation}\label{eq:balanced-modulus}
 \omega_\nu(\varepsilon)=
 \frac{2\kappa_\nu\varepsilon}{1+\sqrt{1-4\kappa_m^2\varepsilon}},
 \qquad \nu\in\{m,F\},\quad 0\le\varepsilon<\varepsilon_0 .
\end{equation}
For $(2,1)$ both moduli vanish identically.
\end{cor}

\begin{table}[htbp]
\centering
\caption{Balanced partitions. Here $h=d-r$ counts the smaller blocks
when $r>0$. The last column gives the maximizing rows of Table~\ref{tab:pairs}.
For row 2 choose the smallest available new destination.}
\label{tab:balanced}
\small
\renewcommand{\arraystretch}{2.05}
\setlength{\tabcolsep}{8pt}
\begin{tabular}{@{}lcccc@{}}
\toprule
Case&$C$&$\kappa_m^2$&$\kappa_F^2$&Attaining row\\
\midrule
$r=0,\ d\ge3$&$2(q-1)$&$\dfrac1{2(q-1)}$&$\dfrac q{2(q-1)}$&2\\
$r=0,\ d=2$&$2(q-1)$&$\dfrac1{4(q-1)}$&$\dfrac q{4(q-1)}$&4\\
$r>0,\ d\ge3,\ h\ge2$&$2q+1$&$\dfrac1{2(q+1)}$&$\dfrac q{2(q+1)}$&2\\
$r>0,\ d\ge3,\ h=1$&$2q+1$&$\dfrac{2q+1}{4(q+1)^2}$&$\dfrac q{2(q+1)}$&2\\
$r>0,\ d=2,\ q\ge2$&$2q+1$&$\dfrac q{2(q+1)(2q+1)}$&$\dfrac{q^2}{(2q+1)^2}$&1 or 4\\
$(2,1)$&$3$&$0$&$0$&---\\
\bottomrule
\end{tabular}
\end{table}

\begin{proof}
For $r=0$, we have $q\ge2$ and $\|X\|_F=\sqrt q\,\|X\|_m$.
In the order of Table~\ref{tab:pairs}, the weighted squared entries are
\[
 \frac1{4q},\qquad \frac1{2(q-1)},\qquad
 \frac1{2(2q-1)},\qquad \frac1{4(q-1)}
\]
whenever the indicated row exists. Row 2 wins for $d\ge3$. For $d=2$
only rows 1 and 4 can occur, and row 4 wins.

For $r>0$ put $m=q+1$, $s=q$ and $C=2q+1$. When $d\ge3$,
row 2 gives the common Frobenius value $q/[2(q+1)]$ for
$\alpha_F^2$. Its largest weighted entry is attained at the smallest
available $p$, giving
\[
 \alpha_m^2=\begin{cases}
  1/[2(q+1)],&p=q\quad(h\ge2),\\
  C/[4(q+1)^2],&p=q+1\quad(h=1).
 \end{cases}
\]
The other rows satisfy the following upper bounds.
\[
 \begin{array}{@{}cccc@{}}
 \toprule
 &\text{Row 1}&\text{Row 3}&\text{Row 4}\\
 \midrule
 \alpha_m^2 & q/[2(q+1)C] & 1/[4(q+1)] & 1/(2C)\\
 \alpha_F^2 & q^2/C^2 & C/[8(q+1)] & q(q+1)/C^2\\
 \bottomrule
 \end{array}
\]
Each is smaller than the corresponding entry from row 2, using
$C^2-2(q+1)^2=2q^2-1>0$ for the last column.

If $d=2$ and $q\ge2$, row 4 has $b=q$, $p=q+1$ and
$c(b,p)=C(q-1)/(q+1)$, so it ties row 1 in both norms. For $q=1$
and $d=2$ we use the discrete convention $\kappa_m=\kappa_F=0$.
In every case with an edge, the two maxima have a common optimizer.
Theorem~\ref{modulus} now gives \eqref{eq:balanced-modulus}.
\end{proof}

\stage{The endpoint for uniform blocks}
If $r=0$ then $\gamma=+\infty$. By \eqref{eq:gram-atoms} the possible
squared weighted separations are $2C,C,4q,4q-2$, with the value $C$
available only when $d\ge3$. Hence
\[
 \sigma^2=\begin{cases}2(q-1),&d\ge3,\\4(q-1),&d=2,\end{cases}
 \qquad \kappa_m=1/\sigma .
\]
In this case the interval can include its right endpoint,
\[
 \omega_m(\varepsilon)=\frac{\sigma}{2}
     \left(1-\sqrt{1-4\varepsilon/\sigma^2}\right),\qquad
 \omega_F(\varepsilon)=\sqrt q\,\omega_m(\varepsilon),
 \qquad 0\le\varepsilon\le\sigma^2/4 .
\]
Indeed at $\Delta=\sigma^2/4$ the first step in Lemma~\ref{nearest}
still gives $\lambda_R\ge1/2$, so \eqref{eq:majority} bounds the distance
by $\sigma/2$. A closest pair spans a boundary edge. Its midpoint
has this loss by \eqref{eq:edge-loss} and lies at distance $\sigma/2$
from $\cR_*$ by the triangle inequality.

\section{Comparison with cube sections and volume products}\label{sec:cube}

Let $Q=P_H\Delta_{N-1}\subset H$, $E=H\oplus\R\Id$ and
$S_E=E\cap[-1/2,1/2]^N$. For $x\in H$ the diagonal fiber satisfies
\[
 x+t\Id\in S_E
 \quad\Longleftrightarrow\quad
 -\tfrac12-\min_i x_i\le t\le\tfrac12-\max_i x_i .
\]
As $\langle x,P_He_i\rangle=x_i$,
$h_{Q-Q}(x)=\max_i x_i-\min_i x_i$. The diagonal length factor is
$\sqrt N$. Integrating over $H$ gives
\begin{equation}\label{eq:cube-fiber}
|S_E|_d=\sqrt N\int_H(1-h_{Q-Q}(x))_+\,dx
=\frac{\sqrt N}{d}|(Q-Q)^\circ|_k .
\end{equation}
Indeed the sublevel set of $h_{Q-Q}$ at $u\ge0$ is $u(Q-Q)^\circ$
in $H$ and $\int_0^1u^k\,du=1/d$. Substitution splits the excess,
\begin{equation}\label{eq:volume-product}
\boxed{\ \eta=
\log\frac{k!|Q|_k|(Q-Q)^\circ|_k}{d}
+\log\frac{\sqrt M}{|S_E|_d}.\ }
\end{equation}

\stage{External inequalities}
For the alternative deduction, assume the following two inequalities
and the equality characterization for cube sections stated below.
\[
 \begin{aligned}
 |Q|_k |(Q-Q)^\circ|_k&\ge d/k! &&\text{(Makai's inequality)},\\
 |S_E|_d&\le\sqrt M &&\text{(cube sections)}.
 \end{aligned}
\]
The first follows in \cite[Theorem 1.1]{lian} from the symmetric
Mahler bound in dimension $d$ stated in \cite{mahler}. The second,
including equality, is \cite[Theorem 1.1]{ky}. Under these hypotheses
both logarithms in \eqref{eq:volume-product} are nonnegative.

Equality forces $E$ to be a balanced signed block space. Since $\Id\in E$,
the signs are constant on each block, yielding $H=H_{\cA}$.
Conversely the balanced spaces attain \eqref{eq:minimum} by \eqref{eq:affine-formulation}.
This deduction requires no Mahler equality classification.

\stage{Normalization}
Let $B_1^N$ be the unit cross-polytope and
$L(Q)=\conv\{\pm(x,1):x\in Q\}$. The isometry
$x+s\Id/\sqrt N\mapsto(x,s)$ identifies
\[
 P_EB_1^N\ \simeq\ \diag(I_k,N^{-1/2})L(Q),\qquad
 S_E^\circ=2P_EB_1^N\quad\text{inside }E.
\]
Thus \eqref{eq:cube-fiber} specializes the polar identity of
\cite[Lemma 2.1]{lian} after scaling. See also \cite[Corollary 7.6]{ky}
for the conditional cross-polytope projection result.

\subsection{How much stability transfers from the cube?}

Assume also \cite[Theorem 6.1 and Corollary 6.2]{ky}. Write $\mathcal B$
for the signed balanced $d$-block spaces and $\mathcal B_+$ for those
containing $\Id$. For $d<N$, the Hilbert--Schmidt distance of \cite{ky}
equals our Frobenius projector distance. By \eqref{eq:volume-product},
\[
 \operatorname{dist}_F(E,\mathcal B)
 \le C_{N,d}^{\rm cube}\log\frac{\sqrt M}{|S_E|_d}
 \le C_{N,d}^{\rm cube}\eta .
\]
For $F\in\mathcal B\setminus\mathcal B_+$ a block of size $m$ with
both signs contributes at least $m-(m-2)^2/m\ge2$ to
$\|(I-P_F)\Id\|^2$. Hence
\[
 \|P_E-P_F\|_F\ge\|(P_E-P_F)\Id/\sqrt N\|\ge\sqrt{2/N}.
\]
Below this threshold the nearest space lies in $\mathcal B_+$.
Removing the common diagonal preserves distance. At or above the threshold
use $D(H)\le\sqrt{2k}$. In both cases,
\[
 D(H)\le\sqrt{kN}\,C_{N,d}^{\rm cube}\eta .
\]
Theorem~\ref{recover} gives an explicit threshold and a rule for
recovering the unique nearest minimizer. Theorem~\ref{rays}
identifies the sharp directions, and Theorem~\ref{modulus} measures
how close a nearly sharp direction must be to this set.

\stage{Local comparison}
For any partition $E_{\cA}=H_{\cA}\oplus\R\Id$ has section volume
$\sqrt{\prod_a m_a}$. The first logarithm in \eqref{eq:volume-product} vanishes
there by \eqref{eq:affine-formulation} and \eqref{eq:cube-fiber}. Subtracting the identity at
$H_{\cA}$ and using Makai's inequality gives
\[
 \eta_{\cA}\ge\log\frac{|S_{E_{\cA}}|_d}{|S_E|_d}.
\]
Ky's local loss theorem also applies to unbalanced blocks, yielding
strict local minimality and a local linear lower bound on this family.
Theorem~\ref{rays} identifies the sharp local ratio and all
directions that attain it.

Along each ray in \eqref{eq:ray-values} the inward copy stays on the
new edge, so the hull remains a simplex. By affine invariance its volume
product is unchanged. The cube term therefore accounts for the entire
signed change in logarithmic volume,
\[
 \log\frac{|S_{E_{\cA}}|_d}{|S_E|_d}
 =\eta_{\cA}=\log(1+t)-\tfrac12\log(1+C_{\cA}t^2).
\]
This change is positive for sufficiently small $t>0$, but it can
be negative farther along a ray at an unbalanced partition. For
example, for block sizes $(5,1)$ we have $C_{\cA}=24$, and at
$t=1/8<1/5$ the formula gives $e^{2\eta_{\cA}}=81/88<1$.
\Needspace{27\baselineskip}
\paragraph{Use of generative AI.}
ChatGPT was used to develop and check mathematical arguments and to draft and revise the exposition.
\phantomsection

\end{document}